\documentclass[a4paper,10pt]{article}
\usepackage[utf8x]{inputenc}
\usepackage{amssymb}

\title{Symplectic reduction and antisymplectic involution}
\author{ Nikolay A. Tyurin\\
BLTPh JINR (Dubna) and  MI RAS (Moscow)}

\date{}

\begin{document}

\maketitle

\begin{abstract} Lagrangian geometry of a given real symplectic manifold $(M, \omega)$, admitting the Hamiltonian action of a group $G$ with the moment map $\mu_G$, is related to the Lagrangian geometry of
the reduced symplectic manifold $(M_{red}, \omega_{red})$ in a rather simple way: for any Lagrangian submanifold $S_0 \subset M_{red}$ one has the corresponding Lagrangian submanifold $S \subset M$, topologically equivalent to a principle $G$ - bundle over $S_0$. The main problem arises with the computation of the reduced symplectic form $\omega_{red}$: even if $M_{red}$ looks quite familiar, the form is very far to be standard. To avoid this explicit calculation one could exploit the following observation: if our given $(M, \omega)$ is equipped with an antisymplectic involution $\tau$ and if this $\tau$ is compatible with the Hamiltonian action of $G$ then it induces certain antisymplectic involution $\tau_{red}$ on the reduced symplectic manifold $M_{red}$. Therefore one can find Lagrangian submanifolds $S_0 \subset M_{red}$ just as the fixed point sets for $\tau_{red}$. Applications presented below concern the study  of the complex Grassmannian ${\rm Gr}(r, n)$: we present new series of Lagrangian submanifolds there.

$$$$


\end{abstract}

Symplectic reduction is a very effective tool in the theory of integrable systems; in particular one can exploit it for the study of the Lagrangian geometry of a given symplectic manifold $(M, \omega)$ admitting the Hamiltonian action of a Lie group $G$. 

Let $(M, \omega)$ be a real symplectic manifold of dimension $2n$. Suppose that a Lie group $G$ acts on $M$ by symplectomorphisms, and, moreover, suppose that the action is Hamiltonian which means that it exists a moment map
$$
\mu_G: M \to {\frak g}^*,
$$
equivariant with respect to the actions of $G$ on the both sides, assuming the coadjoint action on the right hand side. Suppose that it exists an element ${\frak t}$ in the center of ${\frak g}^*$ such that the group $G$ acts freely on the moment map level $\mu_G^{-1}({\frak t}) \subset M$ which induces a $G$ - bundle structure on the natural projection to the quotient space
$$
\pi_{{\frak t}}: \mu^{-1}_G({\frak t}) \to M_{red} = (\mu^{-1}_G({\frak t}))/G,
$$
and the last quotient space $M_{red}$ inherits the reduced symplectic form $\omega_{red}$, see f.e. [1], [2]. By the very construction one has the following simple observation: let $S_0 \in M_{red}$ be a Lagrangian submanifold
in the reduced symplectic manifold which means that $\omega_{red}|_{S_0} \equiv 0$ and ${\rm dim} S_0 = \frac{1}{2} {\rm dim} M_{red}$. Then the preimage $S= \pi_{{\frak t}}(S_0) \subset  \mu^{-1}_G({\frak t}) \subset M$
is Lagrangian as a submanifold in $M$: indeed, the tangent space $T_p S$ is decomposed as the direct sum of the tangent to the orbit $G(p) \subset S$ and the horizontal part, and since $\omega$ vanishes at the first summand by the construction it equals to the lift $\pi_{{\frak t}}^* \omega_{red}$  to $T_p S$ which vanishes due to the Lagrangian condition. 

{\bf Example 0 ([3]).} Consider $\mathbb{C}^{n+1}$ equipped with a hermitian structure as a real symplectic manifold, which admits ${\rm U}(1)$ - action with the moment map $\mu = \sum_{i=0^1} \vert Z_i \vert^2$. For the moment map value ${\frak t} = 1$ the corresponding reduced symplectic manifold is $\mathbb{C} \mathbb{P}^n$ with the standard symplectic form $\omega_{FS}$. Therefore one can take as $S_0$ the real part $\mathbb{R} \mathbb{R}^n \subset \mathbb{C} \mathbb{P}^n$, and lifting it up one gets a Lagrangian submanifold $S$ in the hermitian vector space. This $S$ is isomorphic to the quotient $P_n = (S^1 \times S^n)/ \mathbb{Z}_2$, and P. Pushkar', who found this example in [3], proved that if $n$ is odd then $P_n = S^1 \times S^n$, while if $n$ is even then it is  topologically non trivial as a bundle over $S^n$, looking as a generalized Klein bottle.

Therefore the classification problem of Lagrangian submanifolds in a given symplectic manifold $(M, \omega)$ which admits the Hamiltonian action of a group $G$ can be reduced to a simpler case, turning to the studies of Lagrangian geometry of the reduced $M_{red}$: the only problem is that often it is very hard task to calculate the reduced symplectic form $\omega_{red}$. Confusingly even if one gets a good quotient manifold $M_{red}$, very well known in symplectic geometry, in the particular situation it could appear with certain unknown symplectic form $\omega_{red}$ thus one could not exploit the known facts about Lagrangian geometry of $M_{red}$.

In this situation one additional observation arises. Now suppose that our given $(M, \omega)$ admits certain antisymplectic involution
$$
\tau: M \to M, \quad \quad \tau^* \omega = - \omega,
$$
which is compatible with the Hamiltonian group action: first, $\tau^* \mu_G = \mu_G$, and second for each point $x \in M$ one has $\tau(G_x) = G_{\tau(x)} \subset M$ as orbits. The conditions are sufficiently independent, therefore one needs to fix the both ones. Then if the compatibility conditions take place the involution $\tau$ induces an involution $\tau_{red}: M_{red} \to M_{red}$ such that $\tau_{red}(\omega_{red}) = - \omega_{red}$.
Indeed, due to the first condition $\tau$ preserves the level set $\mu_G^{-1}({\frak t})$ and due to the second condition it interchanges the orbits inside of it therefore $\tau_{red}$ is correctly defined; the resting 
relation comes immediately. 

What this observation gives  us? The reduced antisymplectic involution can be much simpler (or even can have some standard form) than the reduced symplectic form; at the same time the subset of fixed points of $\tau_{red}$
must be isotropical in any case, therefore if it were possible to find an appropriate $\tau$ in the situation above such that the fixed point set for $\tau_{red}$ is Lagrangian then we would get a desired $S_0$.
Moreover, note that the same couple $(M, \omega, G, \mu_G)$ may admit several essentially different compatible  antisymplectic involutions! 

These observations lead to reproving known results, already presented in [4], and establishing new examples of Lagrangian submanifolds in the complex Grassmannian ${\rm Gr} (r, n)$ of projective $r$ - subspaces of $\mathbb{C} \mathbb{P}^n$.
The standard toric action on $\mathbb{C} \mathbb{P}^n$ generates the corresponding $T^n$ action on the Grassmannian, which can be described absolutely explicitly. Fix the standard K\"ahler structure on $\mathbb{C} \mathbb{P}^n$ and a compatible homogeneous coordinate system $[z_0: ... : z_n]$, then the Grassmannian can be equipped with the corresponding Pl\"ucker coordinate system $\{ w_{i_0, ..., i_r} \} $ while the Pl\"ucker embedding equips the Grassmannian with the K\"ahler form which will be considered as symplectic, fixing the Lagrangian condition. 

The standard moment map has the form
$$
\mu_l = \frac{\vert z_l \vert^2}{\sum_{j=0}^n \vert z_j \vert^2}
$$
and it generates the corresponding induced moment map 
$$
\tilde \mu_l = \frac{\sum_{(i_0, ..., i_r) \in J_l} \vert w_{i_0, ..., i_r} \vert^2}{\sum_{i_0<...< i_r} \vert w_{i_0, ..., i_r} \vert^2},
$$
where $J_l$  is the subset of the Pl\"ucker indices such that certain $i_j = l$. The ${\rm U}(1)$- action, generated by $\mu_l$ on $\mathbb{C} \mathbb{P}^n$, is naturally extended on the Grassmannian (since each $r$ - subspace is moved to an $r$ - subspace by the action), and the point is that $\tilde \mu_l$ is precisely the moment map, generated this motion in entire terms of the Grassmannian ${\rm Gr} (r, n)$. Geometrically the value $\tilde \mu_l (\pi)$ for an $r$ - dimensional projective subspace $\pi \subset \mathbb{C} \mathbb{P}^n$ is defined as follows: take the lift to the vector space level and orthogonally project the basis vector $e_l$ to the subspace $V_{\pi}$ which corresponds to $\pi$, --- then the squared norm of the projection gives the value; in particular $\tilde \mu_l(\pi) = 1$ if and only if the point $p_l$, whose all homogenous coordinates  except $z_l$ vanish, lie in the projective subspace $\pi$.

Note that as the complete set $\{\mu_0, ..., \mu_n \}$ underlies  one relation, namely $\sum_{i=0}^n \mu_i \equiv 1$, the corresponding induced moment maps $\{ \tilde \mu_0, ..., \tilde \mu_n \}$ satisy $\sum_{i=0}^n \tilde \mu_i \equiv r+1$, so in our consideration we can exclude $\tilde \mu_0$ and consider $n$ pairwise commuting algebraically independent almost everywhere functions. 

Consider a subtorus $T^k$ spanned by  $\tilde \mu_1, ..., \tilde \mu_k$, such that $k \leq n-r$. Fix the moment map values $c_1,..., c_k$ such that $0 < c_i < 1$ and $\sum_{i=1}^k c_i < 1$. Then for these fixed values one has
$$
{\rm Gr}(r, n) //T^k  \cong {\rm tot} (\underbrace{\mathbb{P}(\tau^{\vee}) \times ... \times \mathbb{P}(\tau^{\vee})}_{k} \to {\rm Gr} (r, n-k)),
$$
where $\tau \to {\rm Gr} (r, n-k)$ is the tautological bundle of rank $r+1$ over the last Grassmannian (see Theorem 2, [4]). 

Recall from [4], that the bounds on the moment map values $c_1, ..., c_k$, given above, ensure that an $r$ - dimensional projective subspace $\pi \subset \mathbb{C} \mathbb{P}^n$, satisfying $\tilde \mu_j(\pi) = c_j$ for each $j = 1, ..., k$, has trivial intersection with the projective subspace $\langle p_1, ..., p_k \rangle$, spanned by basis points $p_1, ..., p_k$; on the other hand the positivity of $c_i$'s dictates $\pi \not\subset \langle p_0, p_{k+1}, ..., p_n \rangle$ . Then for such a subspace $\pi$ one considers the projections to the complimentary part $\langle p_0, p_{k+1}, ..., p_n \rangle$: first, from the subspace $\langle p_1, ..., p_k \rangle$ itself, and then from $k$ subspaces $\langle p_1, ..., \hat p_l, ..., p_k \rangle$, where the hat as usual denotes the absence of this point in the subset. Totally the projections give us an $r$ - dimensional projective subspace $\pi' \subset \langle p_0, p_{k+1}, ..., p_n \rangle$ plus $k$ hyperplanes $H_1, ..., H_k \subset \pi'$; then one proves that this set uniquely determines our given $\pi$ up to $T^k$ - action (see [4]). Globalizing, one encodes this information by a point $[\pi'] \in {\rm Gr}(r, n-k)$ together with $k$ ordered elements in the projectivized fiber of $\tau^{\vee}$ over this point.

Note that despite of the fact that the total space ${\rm tot} (\mathbb{P}(\tau^{\vee}) \times ... \times \mathbb{P}(\tau^{\vee}) \to {\rm Gr} (r, n-k))$ carries a standard symplectic form, coming from algebraic geometry, the reduced symplectic form $\omega_{red}$, coming with the symplectic reduction procedure, is {\it a priory} quite far to be standard. If it is it were possible to immediately construct many new examples of Lagrangian submanifolds both in $M_{red}$ and therefore in our given ${\rm Gr} (r, n)$, but what can be done if we do not know what $\omega_{red}$ really is?

{\bf Example 1.} Although this example was found in [4], here we present a bit different arguments, following our observation above. Namely, consider the standard anti holomorphic involution 
$$
\tau_{can}: \mathbb{C} \mathbb{P}^n \to \mathbb{C} \mathbb{P}^n, \quad \quad \tau_{can}([z_0: ... : z_n]) = [\bar z_0: ... : \bar z_n],
$$
given just by the complex conjugation of the homogenous coordinates. Then it induces that corresponding conjugation $\tau$ on ${\rm Gr}(r, n)$ which is obviously compatible with the $T^k$ - action, described above. 
Therefore the compatibility implies that it is the reduced  conjugation $\tau_{red}$, antisymplectic for $\omega_{red}$. 

The next step: how this $\tau_{red}$ acts on the total space ${\rm tot} (\mathbb{P}(\tau^{\vee}) \times ... \times \mathbb{P}(\tau^{\vee}) \to {\rm Gr} (r, n-k))$? Obviously, if we take any $\pi \subset \mathbb{C} \mathbb{P}^n$ and apply $\tau$ we get the conjugated subspace $\bar \pi$. But since all the subspaces we have used for the projections are real this means that $\tau_{red}$ acts just by the standard conjugation: the point
$[\pi'] \in {\rm Gr}(r, n-k)$ goes to the conjugated point $\bar \pi'$, and the $k$ hyperplanes in $\pi'$ move to the conjugated ones. Therefore the fixed point set for $\tau_{red}$ is formed by real points in the base and in the fibers:
$$
S_0 = {\rm tot} (\underbrace{\mathbb{P}(\tau^{\vee})_{\mathbb{R}} \times ... \times \mathbb{P}(\tau^{\vee})_{\mathbb{R}}}_{k} \to {\rm Gr}_{\mathbb{R}} (r, n-k)),
$$
which has the same real dimension as the complex dimension of the ambient space ${\rm tot} (\mathbb{P}(\tau^*) \times ... \times \mathbb{P}(\tau^*) \to {\rm Gr} (r, n-k))$. Thus $S_0$ is Lagrangian with respect to
the reduced symplectic form $\omega_{red}$, and we can exploit it in the construction of Lagrangian submanifolds in ${\rm Gr} (r, n)$. Lifting it up, we add the $T^k$ fiber, and, as it was established, finally one gets
a series of Lagrangian submanifolds $S_k \subset {\rm Gr} (r, n)$ for $k = 0, ..., n-r$, whose topological type is 
$$
S_k = {\rm tot}(\underbrace{P_r(\tau^{\vee}) \times ... \times P_r(\tau^{\vee})}_{k} \to {\rm Gr}_{\mathbb{R}}(r, n-k)),
$$
where $P_r (\tau^{\vee}) \to {\rm Gr}(r, n-k)$ is the bundle on the Pushkar' manifolds (see Example 0 above), associated with the bundle $\tau^{\vee}$. In particular for $k=0$ one has just the real part ${\rm Gr}_{\mathbb{R}}(r, n) \subset {\rm Gr}(r, n)$; in front, for $k = n-r$, one gets the direct product of the Pushkar' manifolds as the type of Lagrangian submanifolds.

Now let us specialize a bit our construction imposing the following symmetrical condition: fix the moment map values such that $c_1 = ... = c_k = c$, keeping the condition $\sum_{i=1}^n c_i = k \cdot c < 1$. Then one can 
consider another type of conjugation $\tau$, compatible with the group action on ${\rm Gr} (r, n)$.

{\bf Example 2.} Consider for the symmetrical case, described above, the conjugation $\tau_{12}: \mathbb{C} \mathbb{P}^n \to \mathbb{C} \mathbb{P}^n$, given by the combination of the standard complex conjugation and the permutation of the homogenous coordinates $z_1 \leftrightarrow z_2$, so $\tau_{12} ([z_0: ...: z_n]) = [\bar z_2: \bar z_1: ... : \bar z_n]$. Although the induced conjugation $\tau_{12}$ on the Grassmannian ${\rm Gr} (r, n)$ 
interchanges the Pl\"ucker coordinates as well, it is antisymplectic; moreover, it is compatible with the group action for the case $k \geq 2$, assuming that $T^k$ - action is spanned by the first $\tilde \mu_1, ..., \tilde \mu_k$ moment maps. Therefore we have the corresponding conjugation $\tau_{red}$ on the quotient symplectic manifold, antisymplectic with respect to the reduced symplectic form $\omega_{red}$. Therefore we can again find the fixed point subset for $\tau_{red}$: first, note that for this case $\tau_{12}$ preserves $\langle p_0, p_{k+1}, ..., p_n \rangle$ and acts there as the standard conjugation. Therefore if $\pi$ is fixed under the action of $\tau_{12}$ then the projection $\pi' \subset \langle p_0, p_{k+1}, ..., p_n \rangle$ must be real (in the usual sense);  the hyperplanes must satisfy $\bar H_1 = H_2$ and $\bar H_j = H_j$ for each $2< j \leq k$. Thus the fixed point set for this case is the following:
$$
S_0^{(1,2)} = {\rm tot} (\mathbb{P} (\tau^{\vee}) \times \underbrace{\mathbb{P}(\tau^{\vee})_{\mathbb{R}} \times ... \times \mathbb{P}(\tau^{\vee})_{\mathbb{R}}}_{k-2} \to {\rm Gr}_{\mathbb{R}} (r, n-k)),
$$
since for the first pair the correspondence $\bar H_1 = H_2$ implies that one takes in the product of two fibers $\mathbb{P}(\tau^{\vee}) \times \mathbb{P}(\tau^{\vee})$ the subset which is antidiagonal consisting of pairs $(p, \bar p)$, therefore this set is just the projective space itself. And from this description one gets that $S_0^{(1,2)}$ has real dimension equals to the complex dimension of the ambient $M_{red}$.

Now, since we get a Lagrangian submanifold $S_0^{(1,2)}$ in the reduced symplectic manifold $M_{red}$ the lifting procedure, described above, is applicable for this case as well. It remains to find the topological type
of the lifted $S_k^{(1,2)} = \pi_G^{-1}(S_0)$ for this case. The difference with the Example 1 above appears for the first term $\mathbb{P}(\tau^{\vee})$ only: the corresponding $T^2$ - bundle over it is associated
with the direct product ${\cal O}(1) \times {\cal O}(-1)$ (since here we have the anti diagonal embedding in the direct product of two identical projective spaces), and it is not hard so see that the second term gives
the spherization of the bundle $\tau^{\vee}$ and the first term gives the ${\rm U}(1)$ bundle associated with ${\rm det} \tau^{\vee}$. Summing up, we have that
$$
S^{(1,2)}_k = {\rm tot} (S^1(K^{-1}_{{\rm Gr}(r, n-k)}) \times S^{2r+1}(\tau^{\vee}) \times \underbrace{P_r(\tau^{\vee}) \times ... \times P_r(\tau^{\vee})}_{k-2} \to {\rm Gr}_{\mathbb{R}}(r, n-k))
$$
--- the total space of the direct product of the bundles of different types, associated with the same vector bundle $\tau^{\vee} \to {\rm Gr} (r, n-k)$.

{\bf Remark.} For the case  ${\rm Gr}(1, n)$ the last series of examples has been established in [5].

The next step in the discussion: assume that $k \geq 4$, then one can consider another conjugation $\tau_{12,34}$, interchanging simultaneously $z_1 \leftrightarrow z_2, z_3 \leftrightarrow z_4$ in $\mathbb{C} \mathbb{P}^n$.
Let us repeat the arguments above --- then it leads to the appearance of new Lagrangian submanifold $S_0^{(1,2)(3,4)} \subset M_{red}$, and consequently new Lagrangian submanifold $S_k^{(1,2)(3,4)} \subset {\rm Gr}(r, n)$. 

Moreover, we can proceed in this way taking into account the integer part $[\frac{k}{2}]$ and establish the following result:

{\bf Theorem.} {\it For each $k \leq n-r$ and each  $l \leq [\frac{k}{2}]$ it exists a smooth Lagrangian submanifold $S_k^l$ in the Grassmannian $ {\rm Gr}(r, n)$, equipped with the symplectic form by the Pl\"ucker embedding, which has the following topological type:
$$
S^l_k = {\rm tot} ((S^1(K^{-1}_{{\rm Gr}(r, n-k)}))^{\times l} \times (S^{2r+1}(\tau^{\vee}))^{\times l} \times (P_r(\tau^{\vee}))^{\times (k-2l)} \to {\rm Gr}_{\mathbb{R}}(r, n-k)),
$$
where $\tau \to {\rm Gr} (r, n-k)$ is the tautological bundle, and $P_r(\tau^{\vee})$ is the bundle on Pushkar' submanifolds, associated to the dual bundle $\tau^{\vee}$.}

In particular for $k = n-r$ the base is a point, and we get $S_{n-r}^l$ as the direct product of $l$ circles $S^1$, $l$ spheres of dimension $2r+1$ and $k-2l$ copies of the Pushkar' manifold $P_r$ for each
$l \leq [\frac{n-r}{2}]$.

At the end let us remark that in the most interesting case one would deal with a weaker compatibility condition for an antisymplectic involution $\tau$: the construction works for the case when, say, $\tau$ preserves a distinct
moment map level ${\frak t}$ and interchanges the $G$ - orbits which lie in this level only. Then the result for the symplectic reduction made for this moment map level must be the same, but the space of appropriate conjugations
is much bigger, so one could expect to find more examples in this way.

$$
$$

 {\bf References:}

[1]  D. McDuff,  D.Salamon, {\it Introduction to Symplectic Topology}, Oxford Science Publications, 1998; 

[2]  M. Audin, {\it Torus action on symplectic manifolds}, 2nd rev. ed., Progr. Math.,93,Birkhäuser Verlag, Basel, 2004;

[3]  P. E. Pushkar', {\it Lagrange Intersections in a Symplectic Space}, Funct. Anal. Appl., 34:4 (2000), 288–292;

[4]   N. A. Tyurin, {\it Examples of Hamiltonian-minimal Lagrangian submanifolds in ${\rm Gr}(r,n)$}, Izv. Math., 89:2 (2025), 359–371;

[5] N. A. Tyurin, {\it Symplectic reduction and Lagrangian submanifolds of ${\rm Gr}(1,n)$}, Sb. Math., 215:10 (2024), 1426–1439.

\end{document}